\documentclass{article}
\usepackage[left=3.5cm, top=2cm, right=2.5cm, bottom=20mm, nohead, nofoot]{geometry}
\title{On Full Reptend Primes and Cyclic Numbers}
\author{Konstantin Kutsenko\\ Independent researcher\\ ORCID: 0009-0001-4098-1267}
\date{December 2026}

\usepackage[T1]{fontenc}
\usepackage{graphicx}
\usepackage{amsmath}
\usepackage{amssymb}
\usepackage{float}
\usepackage{mathtools}

\DeclarePairedDelimiter\floor{\lfloor}{\rfloor}
\DeclareMathOperator{\ord}{ord}

\graphicspath{{./}}
\DeclareGraphicsExtensions{.pdf,.png,.jpg}
\usepackage[hidelinks]{hyperref}

\begin{document}

\maketitle

\begin{abstract}
\noindent We characterize the full-reptend pairs $(P,b)$ for which the digits in the base-$b$
repetend of $1/P$ are exactly the standard representatives of the units modulo $b-1$: for
$b\ge3$ this occurs precisely when $b=q^a+1$ and $P=q^{a-1}(q-1)+1$, where $q$ is prime and
$a\ge1$; for $b\le10^4$ the only such pairs are $(3,5)$, $(7,10)$ and $(487,730)$.
For an odd prime $P$ and $b\ge2$ coprime to $P$ let $T=\ord_P(b)$ and $C=(b^T-1)/P$;
writing $X_k$, $R_k$ for the discrete Fourier transforms of the digits and remainders
($\omega=e^{2\pi i/T}$) we prove the transfer identity $X_k=(b-\omega^k)R_k/P$. All
even-indexed coefficients with $0<k<T$ vanish (Midy's complement); for full-reptend pairs
($T=P-1$) the odd harmonics are expressed through Dirichlet $L$-functions (equivalently,
through generalized Bernoulli numbers), the middle coefficient is the classical class number
formula $X_{T/2}=-(b+1)h(-P)$ ($P\equiv3\pmod4$, $P>3$), and the exact spectral support is
$\#\{k:X_k\ne0\}=(P+1)/2$. The transfer identity and the Midy zeros are formalized in Lean~4.
\end{abstract}


\section{Introduction}\label{sec:intro}

\noindent When $b$ is a primitive root modulo $P$ the expansion of $1/P$ in base $b$ has period
of maximal length $P-1$, and multiplication by any $1\le n<P$ cyclically permutes its digits; this is the
classical reason why $1/7=0.\overline{142857}$ is called a cyclic number~\cite{kutsenko2021cyclic}.
Its digits are tied to deeper arithmetic: for $P\equiv3\pmod4$ the alternating digit sum of the
period equals the class number multiplied by the explicit factor $-2(b+1)/w_{-P}$
(Girstmair~\cite{girstmair1994popular,girstmair1994digits}, Murty--Thangadurai~\cite{murty2011}),
Midy's theorem~\cite{midy1836,lewittes2007} explains the complement symmetry of the two halves
of the period.

\noindent In this paper these facts are put into a single Fourier framework. Writing $X_k$ and
$R_k$ for the discrete Fourier transforms of the digit and remainder sequences, the long
division $b\,r_n=d_nP+r_{n+1}$ yields in two lines the transfer identity $X_k=(b-\omega^k)R_k/P$
(Section~\ref{sec:12}). Midy's complement kills all nonzero even harmonics; the odd harmonics
are expressed through Dirichlet $L$-functions (equivalently, generalized Bernoulli numbers);
the middle coefficient is the class number formula. The same framework gives the explicit
spectral support $(P+1)/2$ and the Ramanujan sums of the phase sequence.

\noindent Among the full-reptend pairs, the digit set equals the group of units modulo $b-1$ if and
only if $b=q^a+1$, $P=q^{a-1}(q-1)+1$ with $q$ prime (Section~\ref{sec:13}; the formulas
alone do not force the full period). Key identities are formalized in Lean~4 (Section~\ref{sec:15}).

\noindent\textbf{Classical ingredients and the contribution of this note.} The class number
formula (Girstmair; Murty--Thangadurai), Midy's complement symmetry, Ramanujan sums, Gauss
sums and the functional equation of $L$ used below are classical. Character-twisted weighted sums of the digits of rational numbers, which are exactly the $X_k$ for
full-reptend pairs after reindexing by the remainders, are studied by Mizuno~\cite{mizuno2023}
(see also Girstmair~\cite{girstmair2025b} for decimal and octal digits of $1/p$).
In Fourier terms the exact spectral support $\#\{k:X_k\ne0\}=(P+1)/2$ is a direct
corollary of the classical non-vanishing $L(1,\chi)\ne0$ (Section~\ref{sec:12}).
The main result of the paper is the characterization of the full-reptend pairs whose
digit set equals the group of units modulo $b-1$ (Section~\ref{sec:13}): the answer is
$b=q^a+1$, $P=q^{a-1}(q-1)+1$, with the three examples $(3,5)$, $(7,10)$, $(487,730)$
and a proof of the complete list for $b\le 10^4$. The transfer identity
$X_k=(b-\omega^k)R_k/P$ (Section~\ref{sec:12}) is the common frame; the Lean~4
formalization (Section~\ref{sec:15}) covers the transfer identity and the Midy zeros.
We make no priority claims beyond the sources cited.

\section{Full reptend primes}\label{sec:1}

\noindent Let $P$ be an odd prime and $b\ge2$ an integer with $\gcd(b, P) = 1$. $P$ is called a \emph{full reptend prime} in base $b$ if $b$ is a primitive root modulo $P$, i.e.\ the multiplicative order of $b$ modulo $P$ equals $P-1$:
\begin{equation}
  \ord_P(b) = P-1, \qquad\text{equivalently}\qquad b^{(P-1)/q} \not\equiv 1 \pmod P \text{ for every prime } q \mid P-1 .
\end{equation}
Equivalently, $b$ is a generator of the cyclic group $(\mathbb{Z}/P\mathbb{Z})^\times$.
This continues the short note \cite{kutsenko2021cyclic}, where cyclic and sub-cyclic primes were
introduced; here the emphasis is on quantitative digit-level results (digit distribution,
series, Fourier spectra).

\bigskip

\noindent In this case the fraction $1/P$ in base $b$ is purely periodic with period of maximal length $P-1$:
\begin{equation}
  \frac{1}{P} = 0.\overline{d_0 d_1 \ldots d_{P-2}}, \qquad d_n = \floor{\frac{b\, r_n}{P}}, \quad r_n \equiv b^n \pmod P,\ 1\le r_n<P .
\end{equation}

\section{Cyclic numbers}\label{sec:2}

\noindent If $P$ is full reptend in base $b$, the \emph{repetend integer} (a normalized repunit)
\begin{equation}
  C \;=\; \frac{b^{P-1} - 1}{P}
\end{equation}
is a \emph{cyclic number}: multiplication of $C$ by any $1\le n<P$ produces a cyclic permutation of the block of $P-1$ digits (leading zeros kept).
In the language of number theory the residue classes $n\langle b \rangle$ are
\emph{cyclotomic classes} (for full reptend $\langle b\rangle=\mathbb{F}_P^\times$, so there is
just one class); the character sums over them are \emph{Gaussian periods}, whereas the numbers of
solutions of $x+y=1$ in such classes are \emph{cyclotomic numbers}~\cite{berndt1998,dickson1919}.
For the index-2 subgroup ($k=2$, $P\equiv3\pmod4$) the quadratic residues form a
\emph{Paley difference set}~\cite{paley1933}.

\bigskip

\begin{figure}[ht]
  \centering
  \includegraphics[width=0.25\textwidth]{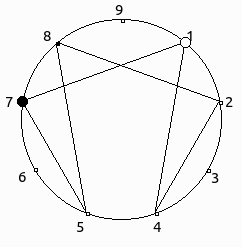}
  \caption{For P = 7, base = 10, C = 142857.}
  \label{fig:image1}
\end{figure}

\bigskip

\noindent For example $142857 \times 3 = 428571$: multiplication by $1\le n<P$ acts as a cyclic permutation of the digits.

\bigskip

\begin{figure}[ht]
  \noindent\includegraphics[width=1.0\textwidth]{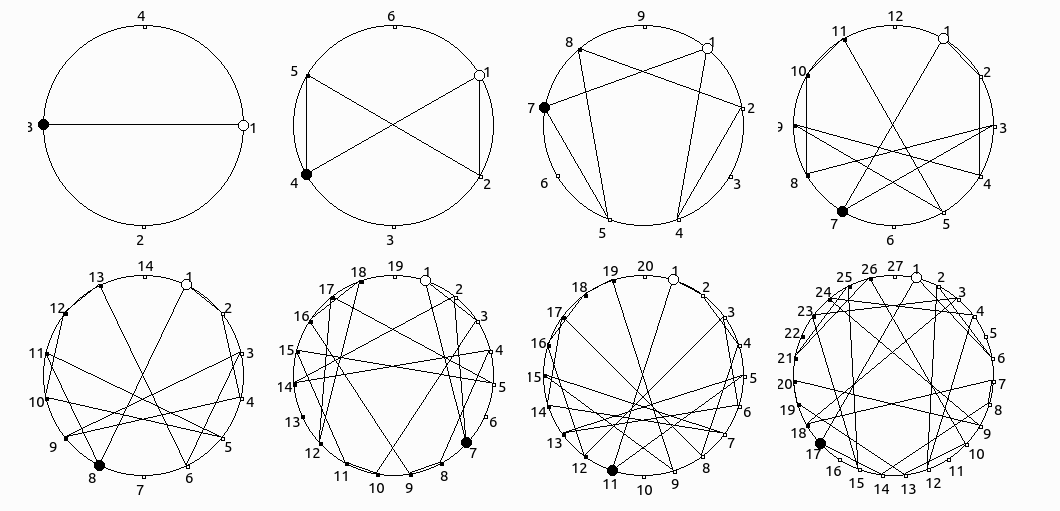}
  \caption{Unique patterns of cyclic numbers for 8 prime numbers starting from 3. Numeric systems for primes 3, 5, 7, 11, 13, 17, 19, 23 are: 5, 7, 10, 13, 15, 20, 21, 28.}
  \label{fig:image2}
\end{figure}

\noindent By Midy's theorem~\cite{midy1836} (generalized by Lewittes~\cite{lewittes2007}) the two halves of a cyclic number of even period, interpreted as base-$b$ integers, sum to $b^{T/2}-1$: for $P=7$, $142+857=999$; for equal blocks of length $m\mid T$, $m<T$, the sum is a multiple of $b^m-1$ (e.g.\ $14+28+57=99$, while the six single digits of $142857$ sum to $27=3\cdot9$, not $9$). The symmetry is apparent in the patterns of Figure~\ref{fig:image2}.
\bigskip

\noindent \textbf{Carousel numbers (Mori).} Let $l\ge2$ and let $c_1,\ldots,c_l$ be digits with $c_1\ne0$. The number $c_1\ldots c_l$ is a \emph{carousel number} if for every $2\le i\le l$ the product $i\cdot(c_1\ldots c_l)$ is a nontrivial cyclic shift $c_j\ldots c_lc_1\ldots c_{j-1}$ with $2\le j\le l$ (the definition of~\cite{mori2020}).
Mori (INTEGERS 2020 \#A77)~\cite{mori2020} proved the inverse problem: every carousel number is a cyclic rotation of the repetend of $1/p$ for a suitable prime $p$, with period length $p-1$. Example: $142857$ ($l=6$, $p=7$).

\bigskip

\noindent The cyclic number is divisible by $b-1$:

\begin{equation}
  C \bmod (b-1) = 0
\end{equation}

\bigskip

\noindent Sum of all digits of the period of $1/P$ in base $b$ (the formula goes back to Leavitt~\cite{leavitt1967}):
\begin{equation}
  \sum_{n=0}^{T-1} d_n = \frac{b-1}{P} \cdot \sum_{r \in \langle b \rangle} r
\end{equation}
where $\langle b \rangle$ is the subgroup generated by $b$ modulo $P$ (the remainders
of the period). For a full reptend prime the subgroup is the whole $(\mathbb{Z}/P\mathbb{Z})^\times$,
$\sum r = P(P-1)/2$, and the digit sum equals $(P-1)(b-1)/2$ --- verified for all full reptend
pairs with $P \le 100$ and $2\le b<P$ (folded) or $P<b<2P$ (unfolded): $782=2\sum_{P\le100}\varphi(P-1)$ cases. Examples: $P=7$, $b=10$:
$1+4+2+8+5+7 = 27 = 6 \cdot 9 / 2$; $P=7$, $b=17$: $2+7+4+14+9+12 = 48 = 6 \cdot 16 / 2$;
$P=11$, $b=2$: $0+0+0+1+0+1+1+1+0+1 = 5 = 10 \cdot 1 / 2$.

\bigskip

\noindent No collisions were found: a search over primes $P \le 1000$ and bases $b \le 1000$ (62\,209 cyclic numbers) produced no two pairs with the same cyclic number; uniqueness is not proved in general (scripts: \url{https://github.com/constcutx/full_reptend}). Moreover, if the base is known, $P$ is recovered from $C$ in the unfolded case ($b>P$): the number of base-$b$ digits of $C$ is $1+\floor{\log_{b}C}=P-1$, which gives $P$; then $(C\cdot P+1)\bmod b=0$ and $C\bmod(b-1)=0$ serve as checks (checked for all $681$ pairs with $P\le120$, $P<b\le120$). In the folded case ($b<P$) the leading zeros of the period break the digit-count recovery. For a \emph{fixed} base $b$, however, $C$ determines $P$ in all cases: the function $f_b(n)=(b^{n-1}-1)/n$ satisfies $f_b(n+1)-f_b(n)=\frac{b^{n-1}(n(b-1)-1)+1}{n(n+1)}>0$ for $n\ge2$, $b\ge2$, so $P_1<P_2$ implies $C(P_1,b)<C(P_2,b)$. We do not know whether this uniqueness holds when both $P$ and $b$ vary.

\bigskip

\noindent In the unfolded case $b>P$ this recovery gives the system
\begin{equation}
  \begin{cases}
    C \bmod (b-1) = 0, \\
    P = \floor{\log_{b} C} + 2, \\
    C\cdot P + 1 \equiv 0 \pmod b . \\
  \end{cases}
 \end{equation}

 \bigskip

\noindent The prime factorization of cyclic numbers is connected with the factorization of repunits in the same base~\cite{francis1988,snyder,jaroma2007}.
Consider the repunit of length $6$ in base $10$: $111111 = 3 \cdot 7 \cdot 11 \cdot 13 \cdot 37$.
For $P = 7 = length + 1$ in the same base, $C = 142857 = (b - 1) \cdot 3 \cdot 11 \cdot 13 \cdot 37$.

\noindent Thus $C$ carries the factor $(b - 1)$ in place of the factor $P$ of the repunit;
and the repunit of length $P - 1$ always contains $P$ as a factor whenever $P$ is full reptend.

\noindent Cyclic numbers grow fast with $P$ and $b$: the period has $T$ digits, whereas the pair $(P,b)$ itself is described by $O(\log(Pb))$ bits.

\bigskip

\section{Spectral theory}\label{sec:12}

\begin{figure}[ht]
  \centering
  \includegraphics[width=0.85\textwidth]{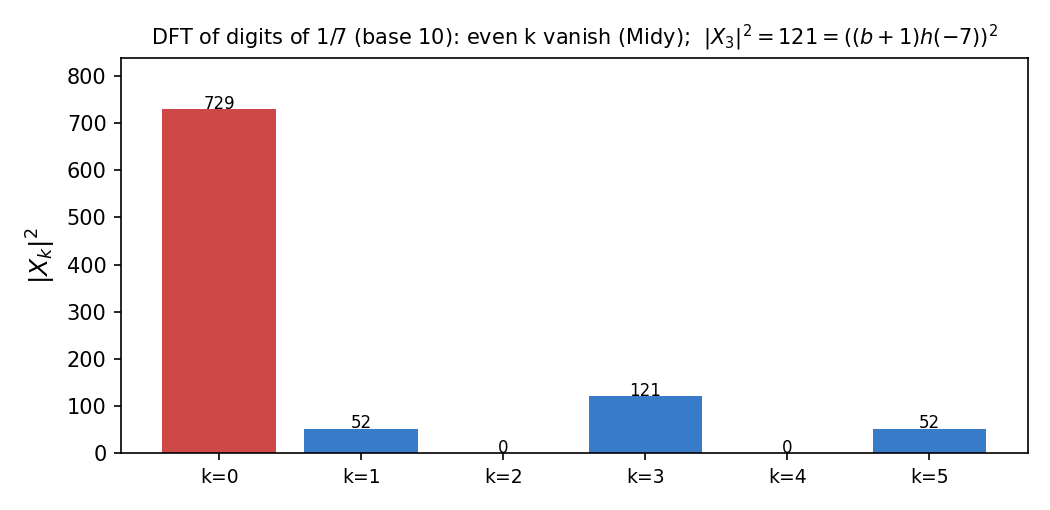}
  \caption{DFT spectrum of the digits of 1/7 in base 10: all even-indexed coefficients with $0<k<T$ vanish by
  Midy's complement; the middle harmonic satisfies $|X_3|^2=121=((b+1)h(-7))^2$ (Section~\ref{sec:12}).}
  \label{fig:dft}
\end{figure}

\noindent \textbf{DFT theorem for the digits of the period.} Let $T = \ord_P(b)$, let $r_n \equiv b^n \pmod P$ ($1 \le r_n \le P-1$) be the remainders and $d_n = \floor{b r_n / P}$ the digits of the period of $1/P$, and let $\omega = e^{2\pi i / T}$. The Fourier transform of the digit sequence is a frequency-dependent scalar multiple of the Fourier transform of the remainder sequence:
\begin{equation}
  X_k = \sum_{n=0}^{T-1} d_n\, \omega^{-kn}, \qquad R_k = \sum_{n=0}^{T-1} r_n\, \omega^{-kn},
  \qquad\qquad
  X_k = \frac{b - \omega^k}{P}\, R_k .
\end{equation}
Proof in two lines: multiply the long-division identity $b\, r_n = d_n P + r_{n+1}$ by $\omega^{-kn}$ and sum over $n$; since $r_T = r_0$ one gets $b\, R_k = P\, X_k + \omega^k R_k$, which is the formula. The modulus identity $|X_k|^2 = |b - \omega^k|^2 |R_k|^2 / P^2$ holds for every pair $(P, b)$ with $\gcd(b, P) = 1$, not only for full reptend.

\bigskip

\noindent \textbf{Midy zeros.} If $T$ is even and $b^{T/2} \equiv -1 \pmod P$ (for even $T$ the congruence is automatic: $b^{T/2}$ is the unique element of order $2$ in $\mathbb{F}_P^\times$; in particular it holds for full reptend, where $T = P-1$), then $d_{n+T/2} = b - 1 - d_n$ and $r_{n+T/2} = P - r_n$. For even $k$ with $0<k<T$ one has $\omega^{-kT/2}=1$ and $\omega^{-k}\ne1$; pairing $n$ with $n+T/2$ gives
\begin{equation}
  R_k=\sum_{n=0}^{T/2-1}\bigl(r_n+(P-r_n)\omega^{-kT/2}\bigr)\omega^{-kn}
      =P\sum_{n=0}^{T/2-1}\omega^{-kn}=0,
\end{equation}
and then the transfer identity gives $X_k=(b-\omega^k)R_k/P=0$:
\begin{equation}
  X_k = R_k = 0 \qquad \text{for every even } k,\ 0<k<T
\end{equation}
(while $X_0=\sum_n d_n=T(b-1)/2\neq0$ is the digit sum, which is $(P-1)(b-1)/2$ for full reptend); only odd harmonics can be nonzero. For full reptend pairs ($T=P-1$): $P \equiv 1 \pmod 4$ kills the middle coefficient $X_{T/2}$ too (because $T/2$ is even), while for $P \equiv 3 \pmod 4$, $P>3$, it is $X_{T/2}=-(b+1)\,h(-P)$ (the case $P=3$ is treated in the Class number paragraph).

\bigskip

\noindent \textbf{L-series form.} For a full reptend pair the surviving odd harmonics have a closed form through Dirichlet L-functions: let $\chi_k$ be the multiplicative character modulo $P$ defined by $\chi_k(b^m) = \omega^{km}$ on the subgroup; for odd $k$ it is non-trivial, hence primitive, with $\chi_k(-1)=\omega^{k(P-1)/2}=(-1)^k=-1$ (an odd character), and $\chi_k(m)=0$ whenever $P\mid m$. Then
\begin{equation}
  |X_k|^2 = \frac{P}{\pi^2}\, \Bigl( b^2 + 1 - 2b \cos \tfrac{2\pi k}{T} \Bigr)\, |L(1, \chi_k)|^2, \qquad k \text{ odd}.
\end{equation}
Indeed $|X_k|=|b-\omega^k|\,|R_k|/P$, and for odd $k$ the residues $r_n$ run over
$\mathbb{F}_P^\times$, so $R_k=\sum_{x=1}^{P-1}x\,\overline{\chi_k}(x)$. In terms of the
generalized Bernoulli number $B_{1,\overline{\chi_k}}=\frac1P\sum_{a=1}^{P-1}a\,\overline{\chi_k}(a)$
this reads $R_k=P\,B_{1,\overline{\chi_k}}$, hence
\begin{equation}
  X_k=(b-\omega^k)\,B_{1,\overline{\chi_k}}=-(b-\omega^k)\,L(0,\overline{\chi_k}),
\end{equation}
and the functional equation of $L$ (see, e.g.\ \cite{apostol1976,davenport2000}) gives
$L(0,\overline{\chi_k})=-\frac{i\,\tau(\overline{\chi_k})}{\pi}L(1,\chi_k)$ with the Gauss sum $\tau(\psi)=\sum_{a=1}^{P-1}\psi(a)e^{2\pi i a/P}$, $|\tau(\overline{\chi_k})|^2=P$, hence
$|R_k|^2=P^3|L(1,\chi_k)|^2/\pi^2$, i.e.\ the modulus formula above (for even $k\ne0$ one has $R_k=X_k=0$ by the Midy zeros, so the form concerns
odd harmonics only).

\smallskip
\noindent \textbf{Exact spectral support.} By the non-vanishing $L(1,\chi_k)\ne0$ of a
non-trivial character (Dirichlet), the modulus formula shows $X_k\ne0$ for every odd $k$,
$0<k<T$. Together with the Midy zeros this gives
\begin{equation}
  \text{for every }k\in\{1,\ldots,T-1\}:\quad X_k=0\iff 2\mid k,
  \qquad
  \#\{0\le k<T:\ X_k\ne0\}=\frac{P+1}{2}.
\end{equation}

\bigskip

\noindent \textbf{Class number.} For a full reptend pair ($T=P-1$) with $P \equiv 3 \pmod 4$, the coefficient $X_{T/2}$ is proportional to the class number of the imaginary quadratic field $\mathbb{Q}(\sqrt{-P})$ (this connection goes back to Girstmair~\cite{girstmair1994popular,girstmair1994digits} and to Murty--Thangadurai~\cite{murty2011}; here it is read off the middle Fourier coefficient):
\begin{equation}
  X_{T/2} = -\frac{2(b+1)}{w_{-P}}\, h(-P),\qquad
  w_{-P}=\#\{\text{roots of unity in }\mathbb{Q}(\sqrt{-P})\},
\end{equation}
so for $P>3$ (where $w_{-P}=2$) this is $-(b+1)\,h(-P)$; for $P=3$ one has $w_{-3}=6$ and
$X_1=-(b+1)/3$ (e.g.\ $P=3$, $b=5$: $X_1=1-3=-2$). The overall sign comes from the classical
evaluation $R_{T/2}=\sum_{a=1}^{P-1}a\left(\frac{a}{P}\right)=-2P\,h(-P)/w_{-P}$ for
$P\equiv3\pmod4$, combined with the L-series form. The instances $(P,b)=(7,10)$ and $(19,10)$, with the actual number-field class number, are formalized in \texttt{x\_alt\_class\_number.lean} (\texttt{xcn\_X7}, \texttt{xcn\_X19}); the general alternating-sum form with the Dirichlet sum $h_-(P)=-\frac1P\sum_{a=1}^{P-1}\left(\frac aP\right)a$ is \texttt{xam\_all} (\texttt{x\_alt\_master\_all.lean}), and $h_-(P)=\mathrm{classNumber}$ for all $p\equiv3\pmod4$, $p\ge7$ is \texttt{ParamFullClose.main\_theorem} (\texttt{param\_full\_close.lean}).
Example $1/7$ in base $10$ ($T = 6$): $X_3 = 1 - 4 + 2 - 8 + 5 - 7 = -11 = -(10+1)\, h(-7)$, and $h(-7) = 1$.

\bigskip

\noindent \textbf{Ramanujan sums and the phase sequence.} For the phase sequence $s_n = e^{2\pi i b^n / P}$, $0 \le n \le P-2$ (full reptend, so $b^n$ runs over $\mathbb{F}_P^\times$), the sums
\begin{equation}
  S(t) = \sum_{n=0}^{P-2} e^{2\pi i t b^n / P} = c_P(t): \qquad S(t) = P - 1 \ \ (t\equiv 0 \bmod P),\qquad S(t) = -1 \ \ (t \not\equiv 0 \bmod P)
\end{equation}
are the Ramanujan sums $c_P(t)$ (the parameter $t$ multiplies the residue $b^n$, not the index $n$; $t$ runs over residues modulo $P$, whereas the DFT index $k$ runs over $\mathbb{Z}/T$); the proof is one line through $\sum_{x \in \mathbb{F}_P^\times} e^{2\pi i x/P} = -1$. These sums are not the DFT of $s_n$: for the (unnormalized) DFT $\hat s_k=\sum_{n=0}^{T-1} s_n \omega^{-kn}$ one has $\hat s_0=-1$ (so $|\hat s_0|^2=1$) and $|\hat s_k|^2=P$ for $1\le k<T$; indeed, with the cyclic autocorrelation $A(j)=\sum_{n=0}^{T-1}s_{n+j}\overline{s_n}=\sum_{x\in\mathbb{F}_P^\times}e^{2\pi i(b^j-1)x/P}$ one has $A(0)=P-1$ and $A(j)=-1$ for $0<j<T$ (a two-level autocorrelation $P-1$/$-1$; cf.\ the almost-perfect sequences of Sidel'nikov~\cite{sidel1969} and Wolfmann~\cite{wolfmann1992}), and the DFT of $A$ is $|\hat s_k|^2$. Thus the DC power is $1$, compared with $P$ at every nonzero frequency.

\bigskip

\section{Digital root and the Vedic square}\label{sec:13}

\begin{figure}[ht]
  \centering
  \includegraphics[width=0.55\textwidth]{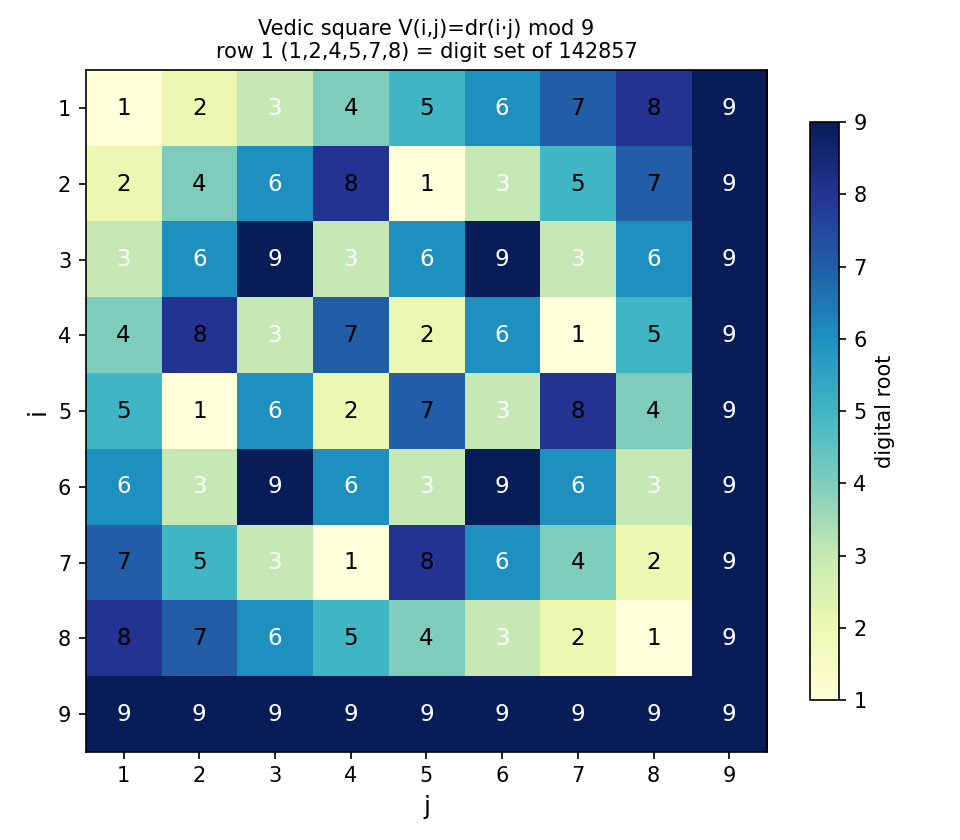}
  \caption{Vedic square $V(i,j)=\mathrm{dr}(i\cdot j)$ modulo 9. Its first row is $(1,2,3,\ldots,9)$; restricted to the units $(\mathbb{Z}/9\mathbb{Z})^\times$ it is $(1,2,4,5,7,8)$ --- exactly the digit set of 142857 (Section~\ref{sec:13}).}
  \label{fig:vedic}
\end{figure}

\noindent The note ``Numerology: no divination, only number theory'' (habr.com/ru/articles/\allowbreak556564)~\cite{kutsenko2021} studies, for $b\ge3$, the digital root $dr_b(x) = x \bmod (b-1)$ (with $0$ mapped to $b-1$), the Vedic square $V(i,j) = dr_b(i\,j)$ and the Latin square obtained from it. The Vedic square connects to cyclic numbers through a single identity:

\noindent \textbf{Digital-root bridge.} From the long-division identity $b\,r_n = P\,d_n + r_{n+1}$, reduced modulo $b-1$ (where $b \equiv 1$), one gets
\begin{equation}
  P\, d_n \equiv r_n - r_{n+1} \pmod{b-1},
  \qquad\text{hence}\qquad
  d_n \equiv P^{-1}\, (r_n - r_{n+1}) \pmod{b-1}
\end{equation}
whenever $\gcd(P, b-1) = 1$. The digits of the period are, modulo $b-1$, the scaled differences of consecutive remainders. If $g = \gcd(P, b-1) > 1$, the congruence determines $d_n$ only modulo $(b-1)/g$; for a full-reptend pair $g=1$ automatically. Consequences: (i) the digital root of a cyclic number is always $b-1$ (the digit sum equals $(P-1)(b-1)/2$); (ii) the product identity $\prod d_n \equiv P^{-T} \prod (r_n - r_{n+1}) \pmod{b-1}$; (iii) for $P = 7$, $b = 10$: $d_n \equiv 4(r_n - r_{n+1}) \pmod 9$, and the difference sequence $[7,1,5,2,8,4]$ has product $2240 = 2^6 \cdot 5 \cdot 7$, equal to the product $1 \cdot 2 \cdot 4 \cdot 5 \cdot 7 \cdot 8$ of the digit set itself (the difference sequence $[7,1,5,2,8,4]$ is a permutation of that set, since multiplication by $4\in(\mathbb{Z}/9\mathbb{Z})^\times$ is a bijection).

\bigskip

\noindent \textbf{Digit set equals the units.} For $m\ge2$ let $U_m=\{u\in\{1,\ldots,m-1\}:\gcd(u,m)=1\}$ be the standard system of representatives of $(\mathbb{Z}/m\mathbb{Z})^\times$. For which full-reptend pairs is the digit set of the period exactly $U_{b-1}$? For $b>P$ there is a complete characterization.

\smallskip
\noindent \textbf{Theorem (unit digit sets).} Let $P$ be an odd prime, $b>P$, and suppose $P$ is full reptend in base $b$. Then the digit set of the period of $1/P$ equals $U_{b-1}$ if and only if there are a prime $q$ and an integer $a\ge1$ such that
\begin{equation}
  b=q^{a}+1,\qquad P=q^{a-1}(q-1)+1 .
\end{equation}

\smallskip
\noindent For $b\ge3$, equality with $U_{b-1}$ forces $b>P$: if $b<P$ the first digit is zero, and $b=P$ is excluded by coprimality. Thus for $b\ge3$ the characterization reads simply: a full-reptend pair has digit set $U_{b-1}$ if and only if $b=q^a+1$, $P=q^{a-1}(q-1)+1$.

\smallskip
\noindent \textbf{Proof.} \emph{(Necessity.)} Put $m=b-1$. Since $b>P$, the $P-1$ digits are pairwise distinct, hence $P-1=\varphi(m)$; also $r\mapsto\floor{br/P}$ is strictly increasing on $1\le r\le P-1$. Let $q$ be the least prime divisor of $m$. Then $1,\ldots,q-1$ are coprime to $m$, so the $(q-1)$-st digit in increasing order is $q-1$: $\floor{b(q-1)/P}=q-1$, i.e.\ $b(q-1)<qP$. With $b=m+1$ and $P=\varphi(m)+1$ this gives $m(q-1)-q\varphi(m)<1$. Since $\varphi(m)\le m(1-1/q)$, one has $m(q-1)-q\varphi(m)\ge0$, and the integer in between is $0$. Hence $\varphi(m)=m(1-1/q)$ and $q$ is the only prime divisor of $m$: $m=q^a$, $P=\varphi(q^a)+1=q^{a-1}(q-1)+1$.
\emph{(Sufficiency.)} Let $b=q^a+1$, $P=q^{a-1}(q-1)+1$. Then $(q-1)b=qP-1$, so
$\frac{br}{P}=\frac{qr}{q-1}-\frac{r}{(q-1)P}$ and, for $1\le r<P$,
$\floor{br/P}=r+\floor{(r-1)/(q-1)}$. For $r=1,\ldots,P-1$ these values are exactly the integers in $[1,q^a-1]$ not divisible by $q$, i.e.\ the units modulo $q^a=m$. Since $P$ is full reptend, the residues run over all $1\le r\le P-1$ and these values are exactly the digits of the period. $\square$

\smallskip
\noindent\textbf{The cases $b\le 10^4$ can be listed without a search.} Write $b=q^a+1$, $P=q^{a-1}(q-1)+1$ as in the theorem. Then $b\equiv q^{a-1}\pmod P$, so full reptend forces $\ord_P(q)=P-1$ and $\gcd(a-1,P-1)=1$; in particular $a$ is even. For odd $q$ one has $P\equiv1\pmod q$ and $\left(\frac qP\right)=-1$; by quadratic reciprocity $q\equiv3\pmod4$.
\begin{itemize}
  \item $q=2$: then $b=2^a+1=2P-1\equiv-1\pmod P$, so $\ord_P(b)=2$ and $P-1=2$, i.e.\ $P=3$, $a=2$.
  \item $a=2$: then $b=q^2+1\equiv q\pmod P$ and $q^3\equiv-1\pmod P$ (as $P=q^2-q+1$), so $\ord_P(q)\mid6$, and full reptend forces $P\in\{3,7\}$.
  \item $a\ge4$, $q\ge3$ odd: from $q^a+1\le10^4$ and $q\equiv3\pmod4$ one gets $q\in\{3,7\}$. For $q=7$ only $a=4$ is possible, giving $P=7^3\cdot6+1=2059=29\cdot71$. For $q=3$ the values $a=4,6,8$ give $P=55$, $487$, $4375$; only $P=487$ is prime. For $P=487$: $3^{243}\equiv-1$ and $3^{162}\equiv232\pmod{487}$; since $486=2\cdot3^5$, this gives $\ord_{487}(3)=486$, and $\gcd(5,486)=1$ yields $\ord_{487}(3^5)=486$; as $b=730\equiv3^5\pmod{487}$, the pair $(487,730)$ is full reptend.
\end{itemize}
This yields exactly the three cases
\begin{center}
\begin{tabular}{cccccc}
$q$ & $a$ & $P$ & $b$ & $b-1$ & $\varphi(b-1)$\\ \hline
$2$ & $2$ & $3$ & $5$ & $4$ & $2$\\
$3$ & $2$ & $7$ & $10$ & $9$ & $6$\\
$3$ & $6$ & $487$ & $730$ & $729$ & $486$\\
\end{tabular}
\end{center}
the last with $b-1=3^6=27^2$ and $P=487$, a base-10 Wieferich prime. The two small pairs are verified directly: $5\equiv-1\pmod3$ gives $\ord_3(5)=2$, and $10^3\equiv-1$, $10^2\equiv2\pmod7$ give $\ord_7(10)=6$. The set $\{1,2,4,5,7,8\}$ is the cyclic group $\langle 2\rangle=\{2^0,2^2,2^1,2^3,2^5,2^4\}\bmod 9$: the digits of $142857$ read as the powers of the generator $2$. Equivalently (Ramanujan sums): $c_9(n)=0$ exactly when $n\bmod 9\in\{1,2,4,5,7,8\}$ --- the digit set of $1/7$ is the zero set of the Ramanujan sum $c_9$~\cite{ramanujan1918}.

\bigskip

\section{Lean 4 formalizations and numerical protocols}\label{sec:15}\label{sec:lean}

We formalize the transfer identity and the Midy zeros in Lean~4 (Lean 4.34.0-rc2, mathlib commit
\texttt{5aedf732}; repository \texttt{github.com/constcutx/lean}, commit \texttt{0cd4efe};
\texttt{\#print axioms} shows only \texttt{propext}, \texttt{Classical.choice}, \texttt{Quot.sound}).
The $L$-function formula and the exact spectral support are proved in the text and are not part of
this formalization (nor are the analytic steps $L(1,\chi)\ne0$ and the functional equation).
The following declarations and numerical protocols accompany the paper:
\begin{center}
\small
\begin{tabular}{@{}p{0.28\textwidth}p{0.26\textwidth}p{0.40\textwidth}@{}}
\textbf{Result in the paper} & \textbf{File} & \textbf{Declaration(s)}\\ \hline
Transfer identity $X_k=(b-\omega^k)R_k/P$ & \texttt{dft\_transfer.lean} & \texttt{DftTransfer.dt\_main}, \texttt{DftTransfer.dt\_main\_article}\\
Midy zeros ($X_k=R_k=0$, even $0<k<T$) & \texttt{dft\_transfer.lean} & \texttt{DftTransfer.dt\_midy\_X\_zero}, \texttt{DftTransfer.dt\_midy\_R\_zero}\\
Class number $h_-(p)=\mathrm{classNumber}(\mathbb{Q}(\sqrt{-p}))$ & \texttt{param\_full\_close.lean} & \texttt{ParamFullClose.main\_theorem}\\
Class-number instances $(P,b)=(7,10)$, $(19,10)$ & \texttt{x\_alt\_class\_number.lean} & \texttt{XAltClassNumber.xcn\_X7}, \texttt{XAltClassNumber.xcn\_X19}\\
General Fourier order & \texttt{x\_alt\_kn.lean}, \texttt{x\_alt\_kn\_n.lean}, \texttt{x\_alt\_master\_all.lean} & \texttt{XAltKn.xk\_general\_theorem}, \texttt{XAltKnN.xkn\_n\_main}, \texttt{XAltMasterAll.xam\_all}\\
Phase sums $S(t)=c_P(t)$ & \texttt{phase\_sequence.lean} & \texttt{PhaseSequence.sum\_phase\_eq\_cU}, \texttt{S\_zero}, \texttt{S\_ne\_zero}, \texttt{S\_abs\_sq}\\
Midy complement (general) & \texttt{midy\_general.lean}, \texttt{midy\_telescope.lean} & \texttt{MidyGeneral.mg\_main}, \texttt{mg\_complement}; \texttt{midy\_pair}, \texttt{midy\_telescope\_pair\_sum}\\
\end{tabular}
\end{center}

\noindent Numerical protocol: \texttt{dft\_digits\_theorem.py} (complex floating point, tolerance
$10^{-12}$; the integer identities are checked exactly in Lean); scripts are collected in
\texttt{github.com/constcutx/full\_reptend}. To recheck from a clean checkout: \texttt{lake exe cache get}, then \texttt{python3 m2\_compile.py <file>}
for the files of the table (the wrapper sets \texttt{LEAN\_PATH}; add \texttt{--olean} to write the
artifact needed by importers; the dependency-ordered cascade is \texttt{compile\_all\_postmerge.py},
README, \S3.4--3.5). In particular \texttt{dft\_transfer.lean} imports only Mathlib and is checked
directly by \texttt{lake env lean dft\_transfer.lean}. The quoted \texttt{\#print axioms} output was produced for
\texttt{dt\_main}, \texttt{dt\_midy\_X\_zero}, \texttt{dt\_midy\_R\_zero} and
\texttt{ParamFullClose.main\_theorem}.

\bigskip

\section{Conclusions and open problems}\label{sec:concl}

\noindent The digit expansion of $1/P$ carries a rigid arithmetic structure which the
discrete Fourier transform turns into a small number of exact identities: the transfer
$X_k=(b-\omega^k)R_k/P$, the Midy zeros, the $L$-function form and, for full-reptend pairs with
$P\equiv3\pmod4$, $P>3$, the class number $X_{T/2}=-(b+1)h(-P)$; the same transform gives the
spectral support $\#\{k:X_k\ne0\}=(P+1)/2$.
Among the full-reptend pairs with $b\ge3$, the digit set is $U_{b-1}$ if and only if
$b=q^a+1$ and $P=q^{a-1}(q-1)+1$ for a prime $q$ and an integer $a\ge1$; the parameter
formulas alone do not imply that $b$ is a primitive root modulo $P$.

\noindent A natural question is whether there are full-reptend pairs $(P,b)$ with
$b=q^a+1$, $P=q^{a-1}(q-1)+1$ beyond $(q,a)=(2,2),(3,2),(3,6)$ (here $b\equiv q^{a-1}\pmod P$, so full reptend forces $\ord_P(q)=P-1$ and $\gcd(a-1,P-1)=1$; in particular $a$ is even, $q=2$ leaves only $a=2$, and odd $q$ forces $q\equiv3\pmod4$).
The analytic steps ($L(1,\chi)\ne0$ and the functional equation) are not formalized; the Lean~4
development covers the transfer identity, the Midy zeros and the class-number sum
(Section~\ref{sec:15}).


\bigskip

\begin{thebibliography}{99}

\bibitem{apostol1976} T.~M. Apostol, \emph{Introduction to Analytic Number Theory}, Springer, 1976.

\bibitem{davenport2000} H.~Davenport, \emph{Multiplicative Number Theory}, 3rd ed., revised by H.~L. Montgomery, Springer, 2000.

\bibitem{kutsenko2021cyclic} K. Kutsenko, ``Cyclic prime numbers'', arXiv:2105.04400 (2021).

\bibitem{midy1836} E. Midy, ``De Quelques Propri\'et\'es des Nombres et des Fractions D\'ecimales P\'eriodiques'', Coll\`ege de Nantes, 1836.

\bibitem{francis1988} R. L. Francis, ``Mathematical Haystacks: Another Look at Repunit Numbers'', College Math. J. 19(3) (1988), 240--246.

\bibitem{lewittes2007} J. Lewittes, ``Midy's theorem for periodic decimals'', Integers 7 (2007), \#A02.

\bibitem{leavitt1967} W. G. Leavitt, ``A theorem on repeating decimals'', Amer. Math. Monthly 74 (1967), 669--673.

\bibitem{sidel1969} V.~M.~Sidel'nikov, ``Some $k$-valued pseudo-random sequences and nearly equidistant codes'', Probl. Inf. Transm. \textbf{5} (1969), no.~1, 12--16.

\bibitem{wolfmann1992} J.~Wolfmann, ``Almost perfect autocorrelation sequences'', IEEE Trans. Inform. Theory \textbf{38} (1992), 1412--1418.

\bibitem{kutsenko2021} K. Kutsenko, ``Numerology: no divination, only number theory'' (in Russian), habr.com/ru/articles/556564 (2021).

\bibitem{ramanujan1918} S. Ramanujan, ``On certain trigonometrical sums and their applications in the theory of numbers'', Trans. Cambridge Philos. Soc. 22 (1918), 259--276 (Ramanujan sums, OEIS A054533).

\bibitem{snyder} W. M. Snyder, ``Factoring repunits'', Amer. Math. Monthly \textbf{89} (1982), 462--466.

\bibitem{jaroma2007} J. H. Jaroma, ``Factoring generalized repunits'', Irish Math. Soc. Bulletin \textbf{59} (2007), 29--35.

\bibitem{berndt1998} B. Berndt, R. Evans, K. Williams, \emph{Gauss and Jacobi Sums}, Wiley, 1998; T. Storer, \emph{Cyclotomy and Difference Sets}, Markham, 1967 (cyclotomic classes, Gaussian periods, cyclotomic numbers).

\bibitem{paley1933} R. E. A. C. Paley, ``On orthogonal matrices'', J. Math. Phys. 12 (1933), 311--320 (Paley difference sets, quadratic residues).

\bibitem{dickson1919} L. Dickson, \emph{History of the Theory of Numbers}, Vol.~I, Carnegie Institution, Washington, 1919 (cyclotomy, Midy).

\bibitem{mori2020} K. Mori, ``On a certain inverse problem for carousel numbers'', INTEGERS 20 (2020), \#A77 (carousel numbers = full reptend periods; e-th power residues).

\bibitem{girstmair1994popular} K.~Girstmair, A ``popular'' class number formula,
\emph{Amer. Math. Monthly} \textbf{101} (1994), 997--1001.

\bibitem{girstmair1994digits} K.~Girstmair, The digits of $1/p$ in connection with class
number factors, \emph{Acta Arith.} \textbf{67} (1994), 381--386.

\bibitem{murty2011} M.~R.~Murty, R.~Thangadurai, The class number of $\mathbb{Q}(\sqrt{-p})$ and
the digits of $1/p$, \emph{Proc. Amer. Math. Soc.} \textbf{139} (2011), 1277--1289.

\bibitem{mizuno2023} Y. Mizuno, ``A certain character twisted average value of the digits of rational numbers and the class numbers of imaginary quadratic fields'', Acta Arith. \textbf{208} (2023), 215--233.

\bibitem{girstmair2025b} K. Girstmair, ``On the decimal and octal digits of $1/p$'', Arch. Math. \textbf{126} (2026), 615--623 (arXiv:2510.07873).

\end{thebibliography}
\end{document}